\documentclass[preprint,11pt,3p,onecolumn,sort&compress]{elsarticle}
\usepackage[english]{babel}			
\usepackage{blindtext}				
\usepackage{graphicx}				
\usepackage{amsthm,amsmath,amssymb}
\usepackage{amsfonts}
\usepackage{float}					
\usepackage{circuitikz}
\usepackage[edges]{forest}
\usepackage{array}
\usepackage{tikz}
\usepackage{acro}
\usepackage{caption}                
\usepackage{subcaption}
\usepackage{xcolor}
\usetikzlibrary{bayesnet,shapes.gates.logic.US,trees,positioning,arrows,shapes.geometric}
\usetikzlibrary{calc,patterns,trees,decorations.pathmorphing,decorations.markings}
\usepackage[hidelinks]{hyperref}	

\usepackage{stanli}
\usepackage{siunitx}
\usepackage{booktabs}				

\journal{}

\usepackage{xparse}
\usepackage{mathtools}

\newcommand{\etal}{\textit{et al}.\ }
\newcommand{\ie}{\textit{i}.\textit{e}.\ }
\newcommand{\eg}{\textit{e}.\textit{g}.\ }

\newcommand{\deriv}[1]{\text{d}#1}

\renewcommand{\epsilon}{\varepsilon} 
\newcommand{\elmtreal}[1]{\in \mathbb{R}^{#1}}

\renewcommand{\vec}[1]{\boldsymbol{\mathbf{#1}}} 
\newcommand{\mat}[1]{\vec{\MakeUppercase{#1}}} 
\newcommand{\trans}{{\mathsf{T}}} 
\newcommand{\hlf}{\frac{1}{2}} 

\DeclarePairedDelimiter{\norm}{\lVert}{\rVert} 

\newcommand{\expect}[2][]{\mathbb{E}_{#1}\left[#2\right]}

\newcommand{\gaussianDistr}[2]{\mathcal{N}\left(#1\,,#2\right)} 

\newcommand{\GP}[2]{\mathit{GP}\left(#1,#2\right)}

\newcommand{\Kt}[3]{k_{#3}\left(#1, #2\right)}

\newcommand{\xstar}[1][]{
\ifthenelse{\equal{#1}{vec}}{\mat{X}_\star}{\vec{x}_\star}
}
\newcommand{\fstar}[1][]{
\ifthenelse{\equal{#1}{vec}}{\vec{f}_\star}{f_\star}
}
\newcommand{\ystar}[1][]{
\ifthenelse{\equal{#1}{vec}}{\vec{y}_\star}{y_\star}
}
\newcommand{\ypred}[1][]{
\ifthenelse{\equal{#1}{vec}}{\hat{\vec{y}}}{\hat{y}}
}
\newcommand{\ytrue}[1][]{
\ifthenelse{\equal{#1}{vec}}{\vec{y}}{y}
}

\usepackage[parfill]{parskip}

\usepackage{lineno}

\usepackage{xcolor}
\newcommand{\revone}[1]{\textcolor{black}{#1}}

\begin{document}

\begin{frontmatter}
    \title{Efficient computation of uncertainty for statistical finite elements using domain decomposition.}

    \author[1]{Brandon J. O'Connell\corref{cor1}}
    \ead{b.j.oconnell@sheffield.ac.uk}

    \author[1]{Keith Worden}

    \author[1]{Timothy J. Rogers}

    \cortext[cor1]{Corresponding author}

    \affiliation[1]{organization={Dynamics Research Group, School of Mechanical, Civil, and Aerospace Engineering, University of Sheffield},
    addressline={Sir Frederick Mappin Building, Mappin Street},
    postcode={S1 3JD},
    city={Sheffield},
    country={United Kingdom}}

    \begin{abstract}
	
 	Finite element methods underpin modern computational mechanics, however their predictive capabilities are fundamentally limited by modelling uncertainties arising from idealised assumptions, variability, and incomplete knowledge. Consequently, statistical and stochastic finite element methods have been developed as principled tools for appropriately considering and incorporating uncertainty into models. Whilst these methods provide a principled means to quantify uncertainty, their required computational cost can often render them impractical for large-scale or complex systems.	However, practical engineering judgement suggests that confidence in model fidelity is often spatially localised to specific materials, components, or subregions of a model; whilst the rest of a domain can be considered well-characterised. This observation motivates a subdomain-based approach to modelling uncertainty, one in which stochasticity is confined to specific regions, where the resulting uncertainty is then propagated to the rest of the solution field. 

	This paper proposes a new approach for modelling structural uncertainty through a subdomain-based approach for stochastic and statistical finite element models. By only considering uncertainty in specific (non-overlapping) subdomains, identified using engineering insight, the proposed method can substantially reduce the dimensionality of the stochastic problem whilst simultaneously preserving a global estimate of the uncertainty. In this work, the proposed approach is demonstrated for the statistical finite element method (statFEM) and applied to static elasticity problems in the context of structural mechanics. The numerical examples demonstrate significant computational savings compared to conventional approaches, whilst maintaining prediction accuracy. This framework provides a scalable pathway towards practical stochastic finite element modelling for complex engineering systems with domain knowledge of uncertainty.  

    \end{abstract}


\end{frontmatter}

\newpage
\section{Introduction} 
\label{sec: Introduction}

Finite element (FE) methods have been the cornerstone of computational mechanics for many years, yet their predictive capabilities are fundamentally limited by modelling uncertainty. Such uncertainty may arise from \revone{incorrect} assumptions, material variability, discretisation error, and incomplete knowledge of structural behaviour \cite{narouie2025mechanical}. As practitioners increasingly seek more informative and reliable tools for risk-based decision-making in engineering, there has been growing interest in developing probabilistic methods that combine physics-based models with observed data under uncertainty \cite{farrar2013shm}.

Whilst stochastic FE methods provide a principled framework for uncertainty quantification, their application to high-resolution or large-scale models is often hindered by the rapid growth in computational cost as uncertainty is introduced across the entire solution domain \cite{arregui2016sfemreview, ghanem1991stochastic}. In particular, approaches that require the computation, propagation, and storage of high-dimensional covariance structures can become prohibitively expensive for large systems \cite{xiu2010numerical}, particularly when uncertainty is represented globally across all spatial degrees of freedom \cite{Girolami2021Statfem}. Crucially, much of this computational burden arises from the assumption that uncertainty \revone{is present} across the entire domain field, leading to stochastic systems of high dimension.

However, practical engineering insight suggests that ones confidence in model fidelity is often spatially localised to specific materials, components, or subregions, whilst other regions can be considered well-characterised \cite{farrar2013shm}. These scenarios naturally arise in many engineering settings including the fields of structural health monitoring (SHM) \cite{farrar2013shm} and reliability analysis \cite{li2026AleatoryEpistemic}, which have primarily motivated this work. In such cases, modelling prior uncertainty across the full-field may be unnecessary. This observation suggests that a subdomain-based approach to uncertainty may be more suitable, in which model parameter (e.g. material property) stochasticity is confined to physically meaningful regions whilst the remainder of the domain is considered deterministic with respect to these quantities. Exploiting this subdomain structure can help enable more scalable stochastic finite element models, without sacrificing global uncertainty estimates and performance. Importantly, the proposed approach does not require an approximate solution to the chosen inference. Instead, the full-field uncertainty is expressed as a linear transformation on the identified subdomain uncertainty, reducing computational overhead --- under the same prior distributions.

Amongst existing approaches to uncertainty quantification and propagation in FE modelling, the statistical finite element method (statFEM) \cite{Girolami2021Statfem} has recently emerged as a principled probabilistic framework in which model uncertainty is explicitly represented through stochastic partial differential equations and combined with noisy observations under a Bayesian inference scheme \cite{duffin2022statfem,duffin2021statfem,akyildiz2022langevin,duffin2025statfem}. \revone{In statFEM, there are four main sources of uncertainty considered: A model parameter $\theta$, the source vector $f$, a model discrepancy $\delta$, and measurement noise $\epsilon$.} Despite the theoretical guarantees \cite{papandreou2023theoretical}, the practical application of statFEM to large-scale problems in structural mechanics remains somewhat limited. Notable examples in the literature include application to the Staffordshire bridge by Febrianto \etal \cite{febrianto2022digital} and the buckling of railway sleepers by Sun \etal \cite{sun2023datainformed}. However, in both cases reduced forms of the statFEM formulation are necessarily employed, with uncertainty represented only in selected \revone{aspects} of the mathematical model; the source or a model parameter, not both simultaneously.

\newpage
One key challenge underpinning the statFEM method is the \revone{computation of the covariance structure}, which scales with complexity $\mathcal{O}(N^4)$ with $N$ as the total number of degrees of freedom. This computational burden currently restricts the application of statFEM to relatively small meshes or to problems for which considerable computational resources are available. Thereby limiting its broader applicability in practical engineering scenarios.

\begin{figure}
	\centering
	\vspace{-3cm}
	\includegraphics[width=0.8\textwidth]{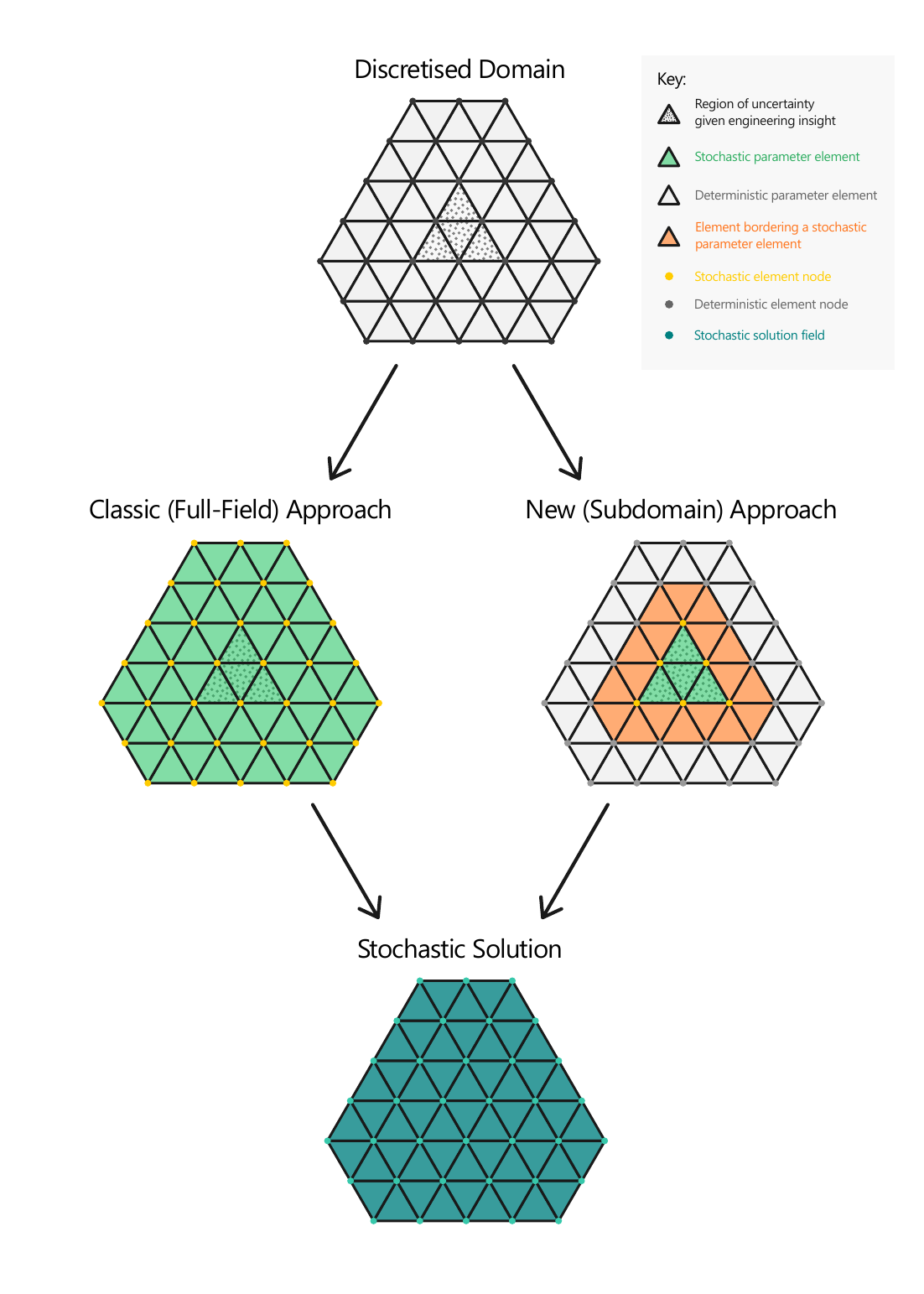}
	\caption{Conceptual motivation for the proposed subdomain-based approach to modelling uncertainty. Conventional stochastic finite element methods \revone{typically require uncertainty be introduced across the entire domain}, however practical engineering judgement suggests that modelling uncertainty is often localised to specific materials or components. \revone{By confining stochasticity in model parameters to the relevant subdomains, the dimensionality of the stochastic problem can be substantially reduced, with the global uncertainty estimate fully recoverable without additional approximation error.}}
	\label{fig: killer fig}
\end{figure}

In this paper, a subdomain-based probabilistic formulation for modelling structural uncertainty within statFEM is proposed. By localising stochasticity to physically meaningful subregions of the finite element domain, the dimensionality of the stochastic problem is substantially reduced, enabling efficient uncertainty propagation without sacrificing accuracy in the uncertainty estimate. The resulting formulation allows uncertainty in both the model parameters and forcing to be considered simultaneously without incurring the prohibitive computational costs associated with \revone{the classic approach}. The diagram introduced in Figure \ref{fig: killer fig} illustrates the conceptual motivation behind the proposed approach. 

The subdomain method introduced herein can be considered general and applicable to a wide class of stochastic FE methodologies formulated similarly to statFEM. In this work it will be demonstrated specifically within the statFEM framework, where it directly addresses the dominant computational bottleneck associated with estimating the statFEM \revone{nodal displacement} covariance. The methodology will be demonstrated using static elasticity problems in structural mechanics, serving to demonstrate both the computational advantages and physical interpretability of the method, \revone{although the proposed approach can be seen as a general strategy for obtaining statFEM solutions to other PDEs.}


\section*{Contributions}

The main contributions of this work are as follows:  

\begin{enumerate}
	\item A new approach for \revone{including} uncertainty at the subdomain level within stochastic finite element models such as statFEM.
	\item An uncertainty propagation strategy that significantly reduces computational cost associated with existing methods, \revone{without introducing additional approximation error.}
	\item A framework compatible with large-scale FE models and standard solvers, enabling practical application across a range of engineering problems.
\end{enumerate}



\newpage
\section{Background}




\subsection{Statistical and Stochastic Finite Elements}

The incorporation of uncertainty in FE and model updating procedures is not a new discipline, with continuous and growing attention \cite{vanmarcke1986randomfields,ghanem1991stochastic, benaroya1998finite,stefanou2009stochastic,xiu2010numerical}. Particular areas of interest include computational efficiency \cite{han2025}, Bayesian approaches \cite{yuen2010bayesian, kiran2025}, and the scalability of these methods \cite{duffin2022lowrank}. 

\revone{A key research challenge has been the coalescence of the two fields of stochastic FE and statistical FE; where the aim is to unify stochastic models and noisy data within a statistical framework.} In stochastic FE, model parameters $\theta$ (\eg material properties) and sources $f$ (\eg loads) are considered uncertain and treated probabilistically. These uncertainties are then propagated through an FE model to obtain probabilistic outputs \cite{liu1986randomfield, stefanou2009stochastic}. In statistical FE, traditional models are combined with noisy data using statistical inference to obtain updated and improved estimates of the system under investigation \cite{marwala2016probabilistic}. Often such an approach is attempted within a Bayesian framework \cite{marwala2016probabilistic, yuen2011bayesian}.

The \emph{statistical finite element method} or statFEM, formally by Girolami in 2021 \etal \cite{Girolami2021Statfem}, provides a unifying approach to these two challenges, synthesising stochastic FE models, \revone{ a discrepancy function,} and noisy observed data under a Bayesian framework to obtain a posterior density over a possible set of solutions. This approach has been the subject of several recent theoretical analyses that establish its convergence properties as analogous to classical FEM \cite{papandreou2023theoretical, karvonen2025error}, and several extensions, including polynomial chaos implementations \cite{narouie2025mechanical} and the use of Gaussian Copula processes \cite{barros2025forward}, illustrating efforts to improve computational efficiency and application.

In the formulation of statFEM, the forward (stochastic FE) problem considers the solution to the PDE as random field (see \cite{liu1986randomfield}) and is solved as a probabilistic FE. This is achieved via the introduction of Gaussian processes (GPs) over the uncertain model parameters and by propagation of the uncertainty through the FE problem. Following discretisation of the domain, the prior probability density over the FE solution is obtained using first-order perturbation (equivalently a Taylor series approximation). The resulting density has a mean, given by the standard FE solution, and an associated covariance (Eq.(27) in \cite{Girolami2021Statfem}); thus approximating the density as Gaussian. It is noted by Girolami \etal that this approximation is only valid for \revone{``small''} variances in the model parameters. 

Inference can then also be performed if desired; combining the stochastic model with observations of the real system. This is achieved by decomposing the observed data $y$ into three random components (see Kennedy and O'Hagan \cite{kennedy2001}): a finite element component $u$, a model misspecification component $d$, and a measurement noise component $e$. With access to the full joint density, the posterior densities over each of the random variables can then be obtained using Bayes' rule. In practice, the mis-specification and measurement components are modelled as GPs with some chosen kernel and controlled by a set of learnable hyperparameters. In this body of work, only the forward problem of statFEM will be considered, \revone{given the inference and inverse problem steps will remain unchanged, owing to the equivalence of the proposed solution to that of original statFEM.}   



\subsection{Domain Decomposition Methods}

Domain decomposition methods are techniques used by practitioners to simplify the overall scale and scope of FE problems to reduce computational cost. These methods often achieve these reductions by partitioning a solution domain into \revone{one or more} subdomains, where several simpler subproblems can be solved independently and later recombined if required \cite{quarteroni1999domain, toselli2004domain}. Consequently, domain decomposition methods have a long, successful history of applications to many deterministic problems \cite{chan1994DomainDecomposition, toselli2005DomainDecomposition, smith1996DomainDecomposition} being primarily focused on developing parallel and machine learning enhanced solvers \cite{smith1996DomainDecomposition, li2020DeepDomain, li2023DeepDomain} or accurately modelling the interfaces between subdomains \cite{sarkar2009DomainDecomposition}. Typically, decomposition methods are categorised as being one of two types \cite{chan1992domains}: 
\begin{enumerate}
	\item Overlapping (Schwarz)
	\begin{equation}
		\Omega = \Omega_{\mathrm{a}} \cup \Omega_{\mathrm{b}} \quad \mathrm{where} \quad \Omega_{\mathrm{a}} \cap \Omega_{\mathrm{b}} = \Omega_{\mathrm{ab}} \ . 
	\end{equation} 
	\item Non-overlapping (Schur complement) 
	\begin{equation}
		\Omega = \Omega_{\mathrm{a}} \cup \Omega_{\mathrm{b}} \quad \mathrm{where} \quad \Omega_{\mathrm{a}} \cap \Omega_{\mathrm{b}} = \varnothing \ . 
	\end{equation}
\end{enumerate}

In the context of stochastic problems, these approaches have also gained increasing attention in their application to sub-structuring and interface modelling \cite{liao2015domain}. For example, in \cite{chen2024stochastic}, Chen et al. employ variable-separation domain decomposition to assist with solving the interface problem in stochastic elliptic PDEs. Sarkar \etal \cite{sarkar2009domain} propose a non-overlapping domain decomposition method with the Schur complement in the physical space, and a functional decomposition in the probability space, for solving stochastic PDEs. Subber \etal \cite{subber2010primal} later extended the work of \cite{sarkar2009domain} to incorporate a preconditioner to assist with determining the coefficients in the interface problem. 

\revone{In this work, the proposed methodology will focus on reducing the computational overhead needed to compute the solution covariance}. Principally shown for statFEM but applicable to other stochastic methods of similar definition. With the inclusion of engineering insight, non-overlapping domain decomposition will be used to simplify the model scope and consequently, reduce the overall computational complexity in the uncertainty quantification.

\section{statFEM for static elasticity problems}

In this section the construction of statFEM for the forward uncertainty problem is recalled whilst explicitly repositioning the problem in the context of static structural systems\footnote{Note the application of statFEM to static structural problems has been demonstrated in \cite{sun2023datainformed} and \cite{febrianto2022digital} but in reduced forms; where the uncertainty is only modelled in the source or model parameter, but not both simultaneously, as will be the case in this work.} given the background of the authors and the nature of the examples provided, \revone{but are not restricted to this class of problems.}

\subsection{\revone{Strong Form}}
\revone{Consider the static, small-strain linear elasticity problem on a bounded domain $\Omega \subset \mathbb{R}^{d}$, with boundary $\partial \Omega = \Gamma_D \cup \Gamma_N$, where $\Gamma_D \cap \Gamma_N = \varnothing$, and $\Gamma$ is a boundary condition.}

The strong form of the equilibrium reads,
\begin{equation}
	- \nabla \cdot \sigma = b \quad \mathrm{in}\ \Omega ,
\end{equation}
where $\sigma$ is the Cauchy stress tensor and $b$ is the body force per unit volume.

Under the assumption of linear elasticity, the constitutive relation is
\begin{equation}
	\sigma = \mathbb{C} : \epsilon(u), \quad \quad \epsilon(u) = \hlf (\nabla u + \nabla u^{\trans})
\end{equation}
where $\epsilon(u)$ is the infinitesimal strain tensor and $\mathbb{C}$ the fourth-order elasticity tensor.

\subsection{\revone{Weak Form}}
\revone{In practice, one relaxes the strict differentiability requirements of the strong form to obtain an alternative integral representation of the PDE known as the weak form, one permits the use of approximate numerical methods (i.e. finite elements).} 

\revone{Multiplying the equilibrium equations by some test function $v$ (vanishing on the boundary $\Gamma_D$) and integrating over the domain $\Omega$, one obtains the weak form:}
\begin{equation}
	\int_{\Omega} (- \nabla \cdot \sigma) \cdot v \deriv{x} = \int_{\Omega} b \cdot v \deriv{x}
\end{equation}



\subsection{The Statistical Finite Element Method (statFEM)}


Following \cite{Girolami2021Statfem}, the uncertainty over the load and varying model parameters must first be defined. In the context of static elasticity, these are the statically applied load, $f$, and a model parameter $\theta$ --- one which has direct affect on the stiffness matrix $K$ --- i.e. a material property like Young's modulus.

The model parameter is assumed to be governed by a GP,

\begin{equation}
    \theta(x) \sim \GP{\bar{\theta}(x)}{\Kt{x}{x'}{\theta}} \ ,
    \label{eq: param gp}
\end{equation}

with mean (denoted $\bar{\cdot}\ $)

\begin{equation}
    \expect[]{\theta(x)} = \bar{\theta}(x)\ ,
\end{equation}

and covariance, described by the kernel $\Kt{x}{x'}{\theta}$,
\begin{equation}
    \mathrm{cov}(\theta(x), \theta(x')) := \expect[]{(\theta(x) - \bar{\theta}(x))(\theta(x') - \bar{\theta}(x'))} = \Kt{x}{x'}{\theta} .
\end{equation}

As noted in \cite{Girolami2021Statfem}, the choice of kernel $\Kt{x}{x'}{\theta}$ is inconsequential to the method but should be chosen appropriately given the desired application. Here it is represented by the squared exponential kernel, of the form
\begin{equation}
    \Kt{x}{x'}{\theta} = \sigma_{\theta}^2 \exp(-\dfrac{\norm{x - x'}^2}{2\ell_{\theta}^2})\ ,
\end{equation}

with scaling $\sigma_{\theta} \elmtreal{+}$ and lengthscale $\ell_{\theta} \elmtreal{+}$.\\

In a similar way, the random source \revone{(or load)} term $f(x)$ can also be modelled as the Gaussian process, 
\begin{equation}
    f(x) \sim \GP{\bar{f}(x)}{\Kt{x}{x'}{f}}
    \label{eq: force gp}
\end{equation}

with mean,
\begin{equation}
    \expect[]{f(x)} = \bar{f}(x)\ ,
\end{equation}

and covariance described by the kernel $\Kt{x}{x'}{f}$,
\begin{equation}
    \mathrm{cov}(f(x), f(x')) := \expect[]{(f(x) - \bar{f}(x))(f(x') - \bar{f}(x'))} = \Kt{x}{x'}{f} \ ,
\end{equation}

also chosen \revone{here} as the squared exponential kernel,

\begin{equation}
    \Kt{x}{x'}{f} = \sigma_f^2 \exp(-\dfrac{\norm{x - x'}^2}{2\ell_f^2})\ ,
\end{equation}

with scaling $\sigma_f \elmtreal{+}$ and lengthscale $\ell_f \elmtreal{+}$.\\

Now, recalling the system of equations for solving the weak form of an elliptic PDE on $\Omega$; specifically in this case the discretised classic linear elasticity problem \cite{bathe1996fe}, one has the following system of equations:
\begin{equation}
	K(\theta) u = f \ ,
	\label{eq: Kuf}
\end{equation}

where $K(\theta) \elmtreal{n_u \times n_u}$ is the global stiffness matrix, $\theta \elmtreal{n_e}$ is the model parameter vector, $u \elmtreal{n_u}$ is the solution vector (nodal displacements), and $f \elmtreal{n_u}$ is the force vector (nodal loads). The \revone{total number of degrees of freedom is denoted} by $n_u$, while the total number of elements is $n_e$.

Assuming the model parameter is constant within each element, the barycentre coordinates of each of the elements can be assembled into a matrix $X^{c} = \left \{ x_e^c \right \}^{n_e}_{e=1}$ such that the parameter can be represented by the multivariate Gaussian density

\begin{equation}
	\theta \sim p(\theta) = \gaussianDistr{\bar{\theta}}{C_{\theta}}\ ,
\end{equation}

where the mean and covariance are obtained from Eq.\eqref{eq: param gp} at the barycentre coordinates. The force vector evaluated at each degree of freedom gives a Gaussian density,

\begin{equation}
	f \sim p(f) = \gaussianDistr{\bar{f}}{C_f}\ ,
\end{equation}

where \revone{$\bar{f}$ is the mean force} and $C_f$ is the covariance matrix obtained by evaluating the kernel $\Kt{x}{x'}{f}$ (see Eq.\eqref{eq: force gp}) at the nodal coordinates $X^{n} = \left \{ x_i^n \right \}^{n_u}_{i=1}$.\\

The next task is to recover the density \revone{\small{$p(u) = \int p(u|\theta,f)p(\theta)p(f)\deriv{\theta}\deriv{f}$}}. Given the many non-linear operations in the discretisation process, a first-order perturbation (Taylor series expansion) is used to approximate the solution statistics (\ie a mean and covariance). The prior density over the FE solution $p(u)$ is this assumed to be approximated by the multivariate Gaussian density,

\begin{equation}
	p(u) \simeq \gaussianDistr{\bar{u}}{C_u}
	\label{eq: prior}
\end{equation} 

with mean
\begin{equation}
	\bar{u} = K(\bar{\theta})^{-1}\bar{f}\ ,
	\label{eq: u bar}
\end{equation}

and covariance
\small
\begin{equation}
	C_u = K(\bar{\theta})^{-1} C_f K(\bar{\theta})^{-\trans} + \sum_e \sum_d (C_{\theta})_{ed} K(\bar{\theta})^{-1} \frac{\partial K(\bar{\theta})}{\partial{\theta}_e}K(\bar{\theta})^{-1} (C_f + \bar{f} \otimes \bar{f}) K(\bar{\theta})^{-\trans} \frac{\partial K(\bar{\theta})^T}{\partial{\theta}_d}K(\bar{\theta})^{-\trans} \ ,
	\label{eq: Cu}
\end{equation}

for $e, d = 1, \dots, n_e$.

As noted by Girolami \etal \cite{Girolami2021Statfem} the true density $p(u)$ will not be Gaussian; the approximation of the covariance in Eq.\eqref{eq: Cu} is only valid for small values of the variance in $\theta$. However, for the case of a deterministic $\theta$ \ie the Young's modulus is known exactly, then the density $p(u|\theta)$ is an affine transformation on $f$ (see \ref{A: Affine Transforms}), resulting in the multivariate Gaussian density,

\begin{align}
	p(u|\theta) &= \int p(u|\theta,f)p(f)\deriv{f}\\
				&= \gaussianDistr{K(\theta)^{-1}\bar{f}}{K(\theta)^{-1}C_f K(\theta)^{-\trans}}\ .
\end{align}

\subsubsection{Computational Complexity}

It is perhaps evident from Eq.\eqref{eq: Cu} that the greatest contributing factor to the high computation of the covariance within statFEM is the nested sum; within which large matrix operations ($O(n_u^2)$), repeated for all element pairs $e,\ d$ ($O(n_e^2)$), are required to compute the uncertainty over the entire solution domain. Combined, these computations result in an overall complexity of $O(n_u^2 n_e^2)$, where $n_e$ is the number of elements and $n_u$ is the total number of nodal degrees of freedom. Moreover, since $n_e$ typically scales linearly with $n_u$ for standard discretisations, the overall complexity can also be considered $O(n_u^4)$. Consequently, accessing the uncertainty over increasingly larger meshes will be computationally prohibitive.

This computational bottleneck is not unique to statFEM and can affect other uncertainty quantification approaches in FEM \cite{arregui2016sfemreview}. It does, however, highlight the ongoing need to find numerical or modelling solutions to such limitations, to improve scalability and ultimately enable broader adoption of statFEM in practical applications.

\section{Modelling uncertainty in subdomains}
\label{sec: Modelling Uncertainty in Subdomains}

It is common when modelling physical systems for practitioners to employ practical `engineering judgement' to inform, guide, or reduce models to better reflect their understanding of a problem \cite{farrar2013shm}. These decisions can greatly simplify models and reduce their required computational cost, \revone{with the use of linear assumptions in FE modelling an example of such a simplification.} When modelling uncertainty in engineering systems, practical insight suggests that confidence in model fidelity is often spatially localised to specific materials, components, or regions \cite{farrar2013shm, friswell2010femu}; whilst the remaining model can reasonably be considered well-characterised. 

These scenarios naturally arise in many engineering settings including SHM and model updating, where damage or model discrepancy is typically confined to localised regions of a structure \cite{farrar2013shm,friswell1995finite}. For example, newly obtained information regarding the degradation of a particular subcomponent may motivate the inclusion of uncertainty in that region, to assess its influence on the global system response. Similar principles underpin many digital twin implementations, which focus on component-level state estimation and asset-specific updating, rather than global uncertainty models \cite{fuller2020digitaltwins}. 

In these settings, random parameterisation across the whole domain may be unnecessary and computationally inefficient. This observation motivates a subdomain-based treatment of uncertainty, in which the stochasticity of system components is confined to specific regions. In the context of stochastic FE modelling, this insight can provide a mechanism for reducing the effective ``stochastic dimensionality'' of the problem, allowing uncertainty quantification to be performed only on the relevant subdomain and propagated to a full global uncertainty estimate.

Consider a domain $\Omega$ that can be separated into two distinct non-overlapping subdomains, categorised by the statistical nature of the model parameter(s) (stochastic $\theta_s$ or deterministic $\theta_d$) such that,
\begin{equation}
	\Omega = \Omega_{\theta_s} \cup \Omega_{\theta_d} \quad \mathrm{where,} \quad \Omega_{\theta_s} \cap \Omega_{\theta_d} = \varnothing \ . 
\end{equation}

Grouping their associated degrees of freedom, the system of equations in Eq.\eqref{eq: Kuf} can be reordered\footnote{\revone{NB. In implementation, direct permutation of the degrees of freedom is not necessarily required. Alternatively the relevant degrees of freedom can be extracted in place. However, considering them reordered in this way aids the explanation.}} to obtain the equivalent block form:
\begin{equation}
	\begin{bmatrix}K_{ss} & K_{sd} \\ K_{ds} & K_{dd} \\ \end{bmatrix}\begin{bmatrix} u_{s}\\ u_{d} \end{bmatrix} = \begin{bmatrix} f_1 \\ f_2 \end{bmatrix} \ ,
	\label{eq: K block}
\end{equation}

\revone{where $K_{ss}$ represents the block of the global stiffness matrix associated with the degrees of freedom of nodes from elements with $\theta_s$, $K_{dd}$ represents the block associated with degrees of freedom of nodes from elements with $\theta_d$, and $K_{sd}$ is the block associated with degrees of freedom of nodes from elements with $\theta_d$ but which border elements with $\theta_s$. Note that these subdomains can be discontiguous and can apply to any subset of the degrees of freedom. The only requirement is that the resulting domains are non-overlapping.}

Similarly, $u_s$ and $u_d$ represent the degrees of freedom partitioned such that $u_s$ are degrees of freedom of nodes from elements with stochastic $\theta$ and $u_d$ for degrees of freedom of nodes from elements with deterministic $\theta$. The variables $f_1$ and $f_2$ represent the corresponding source/load values. As the source vector $f$ could be fully stochastic, fully deterministic, or some fraction thereof (agnostic of the element stochasticity) the notation differs to acknowledge this distinction.

\begin{figure}
	\centering
	\includegraphics[width=0.4\textwidth]{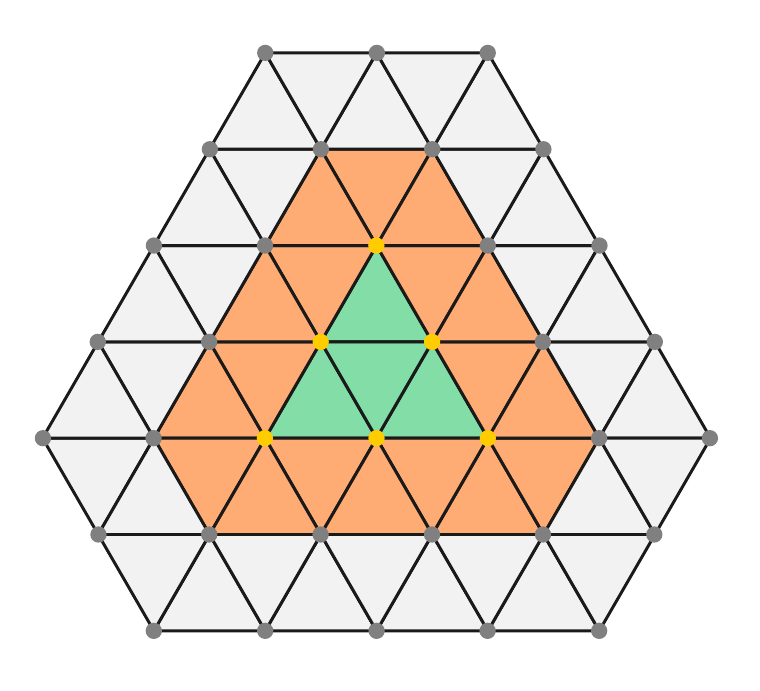}
	\caption{A mesh containing subdomains that are stochastic and deterministic in $\theta$. The (\textcolor{green!70!blue}{green}) inner region represents elements with stochastic $\theta$ and their associated (\textcolor{yellow!80!orange}{yellow}) nodes. The (\textcolor{orange}{orange}) middle region represents elements are deterministic in $\theta$, but border elements with stochastic $\theta$. Finally, the (\textcolor{gray}{grey}) outer region represents elements with deterministic $\theta$, and that do not border any elements with stochastic $\theta$. Any nodes attached to these elements that are not already defined are represented as normal \textcolor{gray!60!black}{(dark grey)} nodes. (For references to colour the reader is referred to the online version of this article.)}
	\label{fig: divided domain}
\end{figure}

To aid understanding, Figure \ref{fig: divided domain} displays a graphic of the different subdomains and their corresponding nodes. In the context of Eq.\eqref{eq: K block}, the stiffness contributions of the \textcolor{green!70!blue}{green}, \textcolor{orange}{orange}, and \textcolor{gray}{grey} elements form the matrices $K_{ss}$, $K_{sd}$ (and $K_{ds}$), and $K_{dd}$, respectively. The degrees of freedom of nodes coloured \textcolor{yellow!80!orange}{yellow}, correspond to $u_s$, and those in 
\textcolor{gray!60!black}{grey} to $u_d$. 

\subsection{Solution via subdomains}


In the context of the problem of linear elasticity, recall the general block matrix equations defined in Eq.\eqref{eq: K block}, 

\begin{equation*}
	\begin{bmatrix}K_{ss} & K_{sd} \\ K_{ds} & K_{dd} \\ \end{bmatrix}\begin{bmatrix} u_{s}\\ u_{d} \end{bmatrix} = \begin{bmatrix} f_1 \\ f_2 \end{bmatrix} \ ,
\end{equation*}

Using the Schur complement method (see \ref{A: Schur Complement}), the solution to this system of equations can instead be expressed as: 
\begin{equation}
	\begin{bmatrix} u_s\\ u_d \end{bmatrix} = \begin{bmatrix} S^{-1} & - S^{-1}K_{ds}K_{dd}^{-1} \\ -K_{dd}^{-1}K_{sd}S^{-1} & (K_{dd}^{-1} + K_{dd}^{-1}K_{ds}S^{-1}K_{sd}K_{dd}^{-1}) \\ \end{bmatrix}\begin{bmatrix} f_1 \\ f_2 \end{bmatrix} \ ,
	\label{eq: schur sys of eqs}
\end{equation}

where the Schur complement is
\begin{equation}
	S \stackrel{\mathrm{def}}{=} K_{ss} - K_{sd}K_{dd}^{-1}K_{ds} \
\end{equation}

If required (as will be the case in this work) one can consider each \revone{block in \eqref{eq: schur sys of eqs}} separately, and solve the inverse problem in stages.

\begin{equation}
	(K_{ss} - K_{sd}K_{dd}^{-1}K_{ds})u_s = f_1 - K_{sd}K_{dd}^{-1}f_2 \ ,
	\label{eq: schur eq 1}
\end{equation}

One can then solve for $u_s$ to obtain:
\begin{equation}
	u_s = (K_{ss} - K_{sd}K_{dd}^{-1}K_{ds})^{-1}(f_1 - K_{sd}K_{dd}^{-1}f_2) \ .
	\label{eq: schur u_s}
\end{equation}

Similarly,
\begin{equation}
	K_{dd}u_d = f_2 - K_{ds}u_s \ .
	\label{eq: schur eq 2}
\end{equation}

Substituting for $u_s$, one can solve for $u_d$,
\begin{equation}
	u_d = K_{dd}^{-1}(f_2 - K_{ds}u_s)\ ,
	\label{eq: schur u_d}
\end{equation}

to obtain the full field solution. This approach gives an identical solution for $u$ as solving the original system of equations (Eq.\eqref{eq: Kuf}). The benefit of decomposing the solution steps in the context of statFEM, will be a significant computation gain when only one subdomain has stochastic $\theta$. Achieving this gain will be the focus of the following subsection. 

\subsection{Computing uncertainty in StatFEM using subdomains} \label{sec: subdomain statfem deriv}

Once again recall the block system of equations from Eq.\eqref{eq: K block}:
\begin{equation*}
	\begin{bmatrix}K_{ss} & K_{sd} \\ K_{ds} & K_{dd} \\ \end{bmatrix}\begin{bmatrix} u_{s}\\ u_{d} \end{bmatrix} = \begin{bmatrix} f_1 \\ f_2 \end{bmatrix} \ .
\end{equation*}

\revone{The decomposition of the system into two non-overlapping subdomains based on the stochastic behaviour of an element (with respect to the model parameter(s) $\theta$), helps to distinguish which terms in the model are random, specifically: $K_{ss}$, $f_1$ and $f_2$, and those which are deterministic: $K_{sd}$, $K_{ds}$ and $K_{dd}$.}

\revone{As with the original problem, the full solution vector $u$ will be random. It will now be shown that it can be recovered in stages. This separation of the problem into two sub-problems is highly advantageous in terms of computing the covariance of the solution. It will be shown that a reduced size problem can be solved for $u_s$ and the uncertainty projected onto the full-field solution.}

Begin by considering the smaller linear system which must be solved for $u_s$, as in Eq.\eqref{eq: schur eq 1}, 

\begin{equation}
	\tilde{K} u_s = \tilde{f} \ ,
	\label{eq: tilde kuf}
\end{equation}

where 
\begin{equation}
	\tilde{K} = (K_{ss} - K_{sd}K_{dd}^{-1}K_{ds})\ ,
	\label{eq: K_tilde}
\end{equation}

is the Schur complement, and 
\begin{equation}
	\tilde{f} = f_1 - K_{sd}K_{dd}^{-1}f_2 \ .
\end{equation}  

\revone{Before the covariance of this reduced model can be computed using Eq.\eqref{eq: Cu}, the random variables $\tilde{K}$ and $\tilde{f}$ must be appropriately defined. Considering the expression for $\tilde{K}$ in Eq.\eqref{eq: K_tilde}, the term $K_{ss}$ is a random variable with respect to the stochastic parameter $\theta_s$. The second term $-K_{sd}K_{dd}^{-1}K_{ds}$ is deterministic with respect to $\theta_d$. Now consider the distribution on the forcing, given the partition between $u_s$ and $u_d$.}

The force $f$ cn be written as a joint distribution between $f_1$ and $f_2$, where $f_1$ are the forces acting on the degrees of freedom $u_s$, and $f_2$ those acting on $u_d$.  
\begin{equation}
	f = \begin{bmatrix} f_1 \\ f_2 \end{bmatrix} = \gaussianDistr{\begin{bmatrix} \bar{f}_1 \\ \bar{f}_2\end{bmatrix}}{\begin{bmatrix} C_{f_1f_1} & C_{f_1f_2}\\ C_{f_2f_1} & C_{f_2f_2}\end{bmatrix}} \ ,
	\label{eq: force joint}
\end{equation}

then distribution over $\tilde{f}$ will take the form:   
\begin{equation}
	\tilde{f} \sim \gaussianDistr{\bar{\tilde{f}}}{C_{\tilde{f}}} \
	\label{eq: f_tilde distribution}
\end{equation}

where
\begin{equation}
	\bar{\tilde{f}} = \bar{f}_1 - K_{sd}K_{dd}^{-1}\bar{f}_2 \ ,
\end{equation}

and 
\begin{equation}
	C_{\tilde{f}} = C_{f_1f_1} - C_{f_1f_2}K_{dd}^{-1}K_{ds} - K_{sd}K_{dd}^{-1}C_{f_2f_1} + K_{sd}K_{dd}^{-1}C_{f_2f_2}K_{dd}^{-1}K_{ds} \ .
	\label{eq: C_f_tilde}
\end{equation}


Now the statFEM solution for $u_s$, is computed using the usual procedure (Eq.\eqref{eq: u bar} and Eq.\eqref{eq: Cu}) on the reduced linear system in Eq.\eqref{eq: tilde kuf}.

\begin{equation}
	u_s \sim \gaussianDistr{\bar{\tilde{K}}^{-1}\bar{\tilde{f}}}{C_{u_s}} \ ,
	\label{eq: u_s distribution}
\end{equation}
where,
\small
\begin{equation}
	C_{u_s} = \tilde{K}(\bar{\theta})^{-1} C_{\tilde{f}} \tilde{K}(\bar{\theta})^{-\trans} + \sum_{\tilde{e}} \sum_{\tilde{d}} (C_{\theta})_{\tilde{e}\tilde{d}} \tilde{K}(\bar{\theta})^{-1} \frac{\partial \tilde{K}(\bar{\theta})}{\partial{\theta}_{\tilde{e}}}\tilde{K}(\bar{\theta})^{-1} (C_{\tilde{f}} + \bar{\tilde{f}} \otimes \bar{\tilde{f}}) \tilde{K}(\bar{\theta})^{-\trans} \frac{\partial \tilde{K}(\bar{\theta})^T}{\partial{\theta}_{\tilde{d}}}\tilde{K}(\bar{\theta})^{-\trans} \ .
	\label{eq: Cus}
\end{equation}  

Once in possession of the covariance of the reduced subdomain, the full covariance over the entire solution field can be obtained. Recall that the remaining part of the solution field, $u_d$, is defined as (Eq.\eqref{eq: schur u_d}):
\begin{equation*}
	u_d = K_{dd}^{-1}(f_2 - K_{ds}u_s) \ .
\end{equation*}

Given distributions over $f_2$ and $u_s$, the resulting distribution over $u_d$ is,   
\begin{equation}
	u_d \sim \mathcal{N}\left(\bar{u}_d, C_{u_d} \right)\ ,
\end{equation}

where
\begin{equation}
	\bar{u}_d = K_{dd}^{-1}\bar{f}_2 - K_{dd}^{-1}K_{ds}\bar{u}_s \ ,
\end{equation}

and
\begin{equation}
	C_{u_d} = K_{dd}^{-1}C_{{f_2}{f_2}}K_{dd}^{-1} + K_{dd}^{-1}K_{ds}C_{u_s}K_{ds}^T K_{dd}^{-T} - K_{dd}^{-1}C_{{f_2}{u_s}}K_{sd}K_{dd}^{-1} - K_{dd}^{-1}K_{ds}C_{{u_s}{f_2}}K_{dd}^{-1} \  .
	\label{eq: Cu_d v1}
\end{equation}

Given that $C{{u_s}{f_2}}$ is not directly accessible, one can compute it using the covariance of the stochastic subdomain $C_{u_s}$ and the covariance of the forcing $C_f$ (\ref{A: Derivation C_{{u_s}{f_2}}}). The resulting expression for the covariance is given by,
\begin{equation}
	C_{u_s f_2} = \bar{\tilde{K}}^{-1}(C_{{f_1}{f_2}} - K_{sd}K_{dd}^{-1}C_{{f_2}{f_2}}) \ .
\end{equation}

\revone{Substituting into Eq.\eqref{eq: Cu_d v1}, one obtains the full expression for $C_{u_d}$,}
\begin{multline}
	C_{u_d} = K_{dd}^{-1}C_{{f_2}{f_2}}K_{dd}^{-1} + K_{dd}^{-1}K_{ds}C_{u_s}K_{ds}^T K_{dd}^{-T} - K_{dd}^{-1}(C_{{f_1}{f_2}} - K_{sd}K_{dd}^{-1}C_{{f_2}{f_2}})^{T}\bar{\tilde{K}}^{-T}K_{sd}K_{dd}^{-1} \\ - K_{dd}^{-1}K_{ds}\bar{\tilde{K}}^{-1}(C_{{f_1}{f_2}} - K_{sd}K_{dd}^{-1}C_{{f_2}{f_2}})K_{dd}^{-1} \  .
\end{multline}

The final step is to compute the cross covariance between the random variables $u_s$ and $u_d$ (see \ref{A: Derivation C_{{u_s}{u_d}}}).

\begin{align}
	C_{{u_s}{u_d}} = (C_{{u_s}{f_2}} - C_{u_s} K_{sd}) K_{dd}^{-T} \ .
\end{align}

The full covariance $C_u$ can therefore be defined as,
\begin{equation}
	C_u = \begin{bmatrix} C_{u_s} & (C_{{u_s}{f_2}} - C_{u_s} K_{sd}) K_{dd}^{-T} \\ \\ K_{dd}^{-1}(C_{{f_2}{u_s}} - K_{ds}C_{u_s}) & C_{u_d} \\ \\ \end{bmatrix} \ .
	\label{eq: Cu_subdomain}
\end{equation}

\newpage
\section{Results}
\label{sec: results}

This section presents the results from simulations using statFEM and the proposed subdomain approach to model the static deflection of an \revone{encastr\'{e}} beam. The first case study will model uncertainty in the stiffness only (given the Young's modulus as a random field), whilst the second study will assume there is uncertainty in both the stiffness and the applied forcing. In each example, the covariance estimates obtained using the proposed subdomain approach will be shown identical to those obtained using statFEM. Finally, a computational improvement study will also be presented to evaluate the computational benefits of the proposed approach\footnote{All simulations were executed on a Dell Precision 3940 Laptop equipped with an Intel Core Ultra 7 155H processor (16 cores, base speed 1.4 GHz), 32 GB RAM, running Windows 11 (64-bit) and Python 3.13. The code used to generate the results in this section will be made available on acceptance here: \texttt{GitHub link}}.

\begin{figure}[h]
	\centering
	\includegraphics[width=0.8\textwidth]{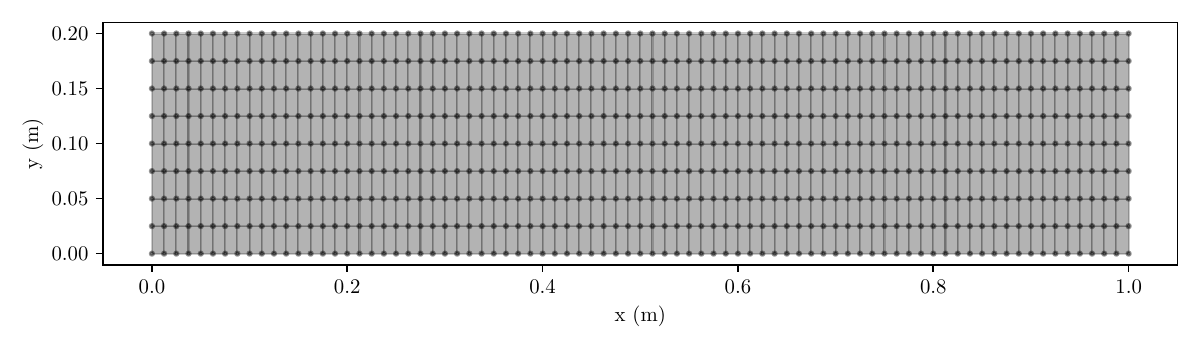}
	\caption{The finite element mesh used to model the 2D beam problem, which consists of 640 first-order quadrilateral elements and 729 nodes with two degrees of freedom per node.}
	\label{fig: mesh}
\end{figure}

A two-dimensional 640 element mesh was generated for a simple rectangular beam using first-order quadrilateral elements, resulting in 729 nodes with two degrees of freedom per node, see Figure \ref{fig: mesh}. The geometric and material properties used to model the beam are provided in Table \ref{table: geomat params} in \ref{A: Model Parameters}. The beam was modelled as having zero-Dirichlet boundary conditions applied on the left and right edges at $x=0$ and $x=L$. The beam was also subject to a distributed load on the top edge, with the force applied in the negative y-direction. Depending on the case study, this force was either modelled as deterministic (Section \ref{sec: uncertain model parameter only}) or stochastic (Section \ref{sec: uncertain force and model parameter}).

\subsection{Uncertain model parameter only}\label{sec: uncertain model parameter only}

\begin{figure}[h]
	\centering
	\includegraphics[width=0.8\textwidth]{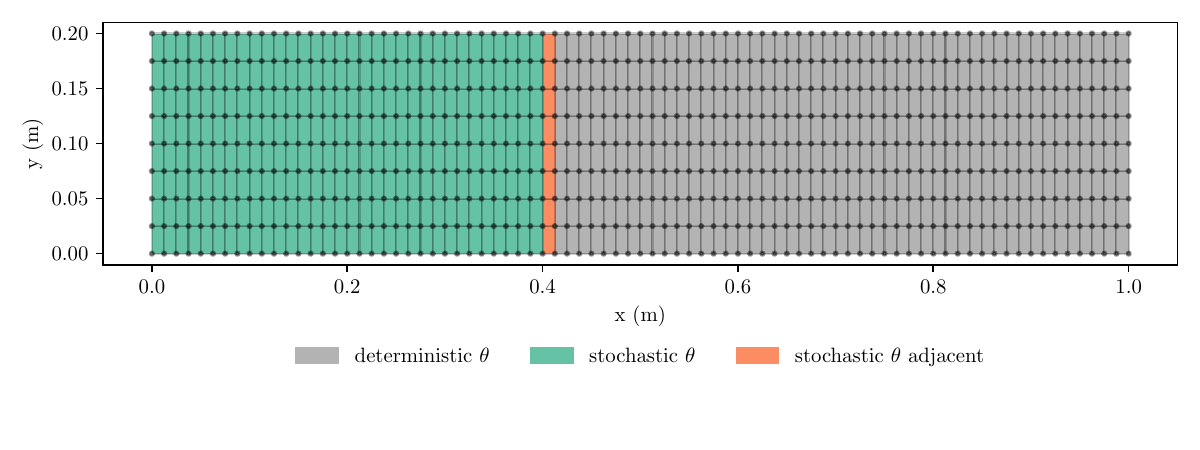}
	\caption{The statFEM mesh with individual elements distinguished by their relevant subdomain: deterministic, stochastic, and stochastic adjacent. In this study, elements in the first 40\% of the mesh (from the left-hand edge) were considered stochastic.}
	\label{fig: Subdomain Mesh}
\end{figure}

\begin{figure}[H]
	\centering
	\begin{subfigure}{0.49\textwidth}
		\centering
		\includegraphics[width=\textwidth]{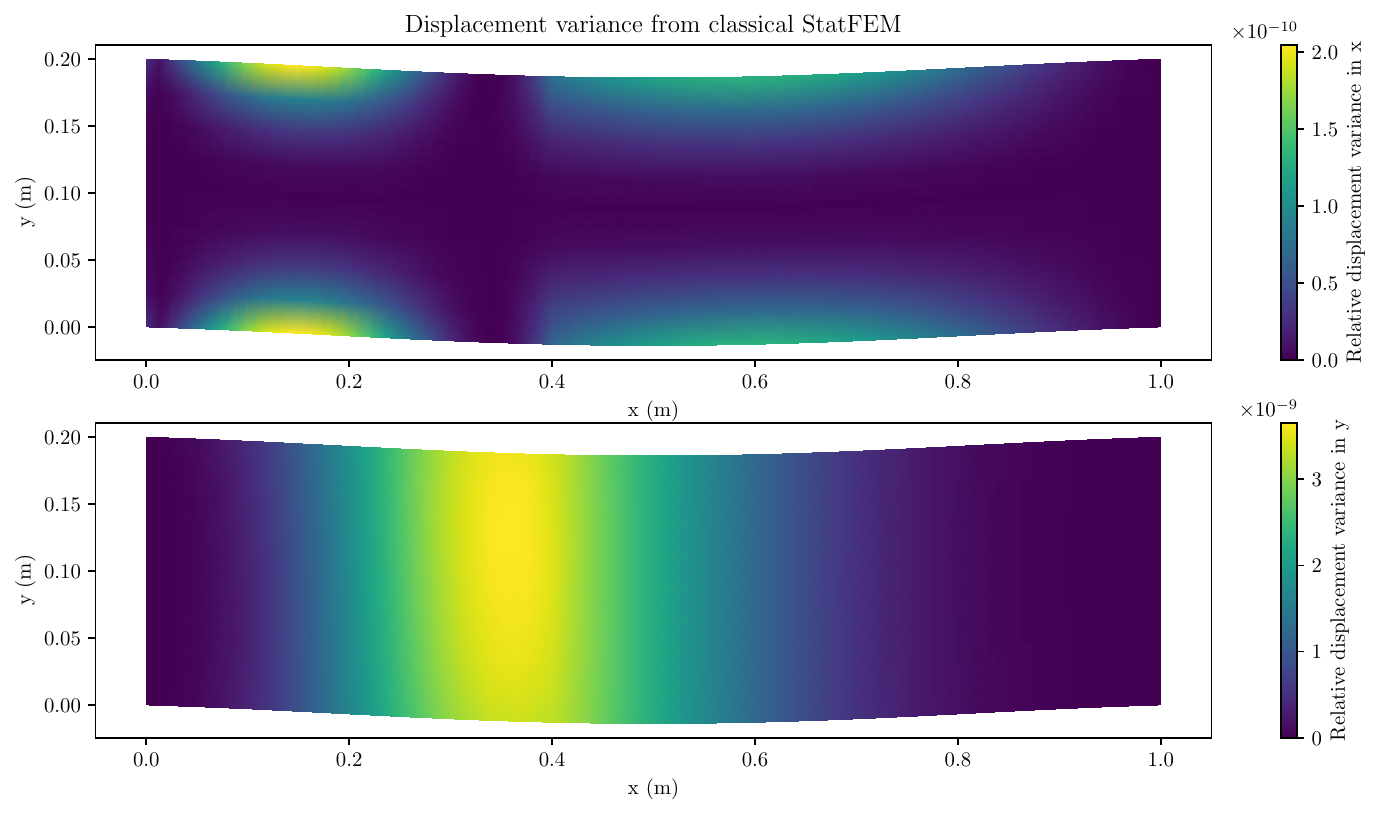}
		\caption{Classical statFEM}
		\label{fig: Cu-full displ variance}
	\end{subfigure}
	\hfill
	\begin{subfigure}{0.49\textwidth}
		\centering
		\includegraphics[width=\textwidth]{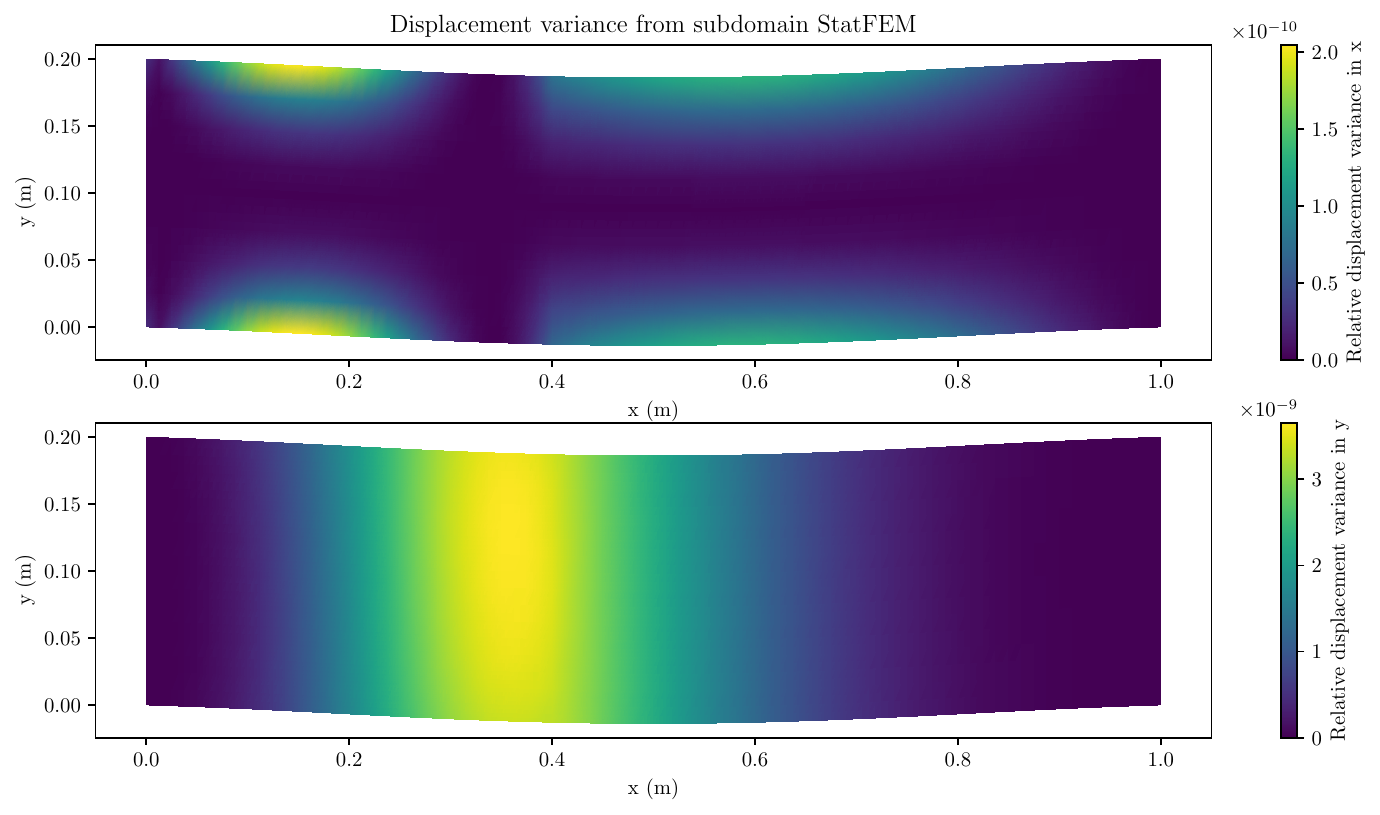}
		\caption{Subdomain statFEM}
		\label{fig: Cu-jax displ variance}
	\end{subfigure}
	\caption{Computed displacement variance estimates obtained using classical statFEM and the proposed subdomain approach for the case where only the stiffness is modelled as uncertain. (top) Relative displacement variance in x-direction. (bottom) Relative displacement variance in y-direction.}
\end{figure}

In this first study, the Young's modulus of the beam was modelled as a GP with a constant mean of 200 GPa and a covariance function defined by a squared exponential kernel with length scale $\ell_E = 10$ and variance $\sigma^2_E = 3 \times 10^{18}$ GPa$^2$. A deterministic downward force of $5 \times 10^7$ N and was applied to the top edge of the beam, shared evenly across all top-surface nodes. The first 40\% of the beam (starting from the left-most edge) was modelled as stochastic with the remaining 60\% modelled as deterministic with a fixed Young's modulus of 200 GPa. The partitioned domain is shown in Figure \ref{fig: Subdomain Mesh}. The computed displacement variance estimates obtained with classical statFEM and the proposed subdomain approach are shown in Figures \ref{fig: Cu-full displ variance} and \ref{fig: Cu-jax displ variance}, respectively. Using the relative $L_2$ norm error, defined as:

\begin{equation}
	\epsilon = \left\lVert \tilde{C}_u(x,x) - C_u(x,x) \right\rVert / \left\lVert C_u(x,x) \right\rVert
\end{equation}

where $\tilde{C}_u(x,x)$ is the covariance computed through the subdomain approach, and $C_u(x,x)$ is that using the classic full-domain approach, the error was found to be $
2.66 \times 10^{-13}$, indicating exact agreement between the two approaches, down to machine precision.

\subsection{Uncertain force and model parameter} \label{sec: uncertain force and model parameter}

\begin{figure}[H]
	\centering
	\begin{subfigure}{0.49\textwidth}
		\centering
		\includegraphics[width=\textwidth]{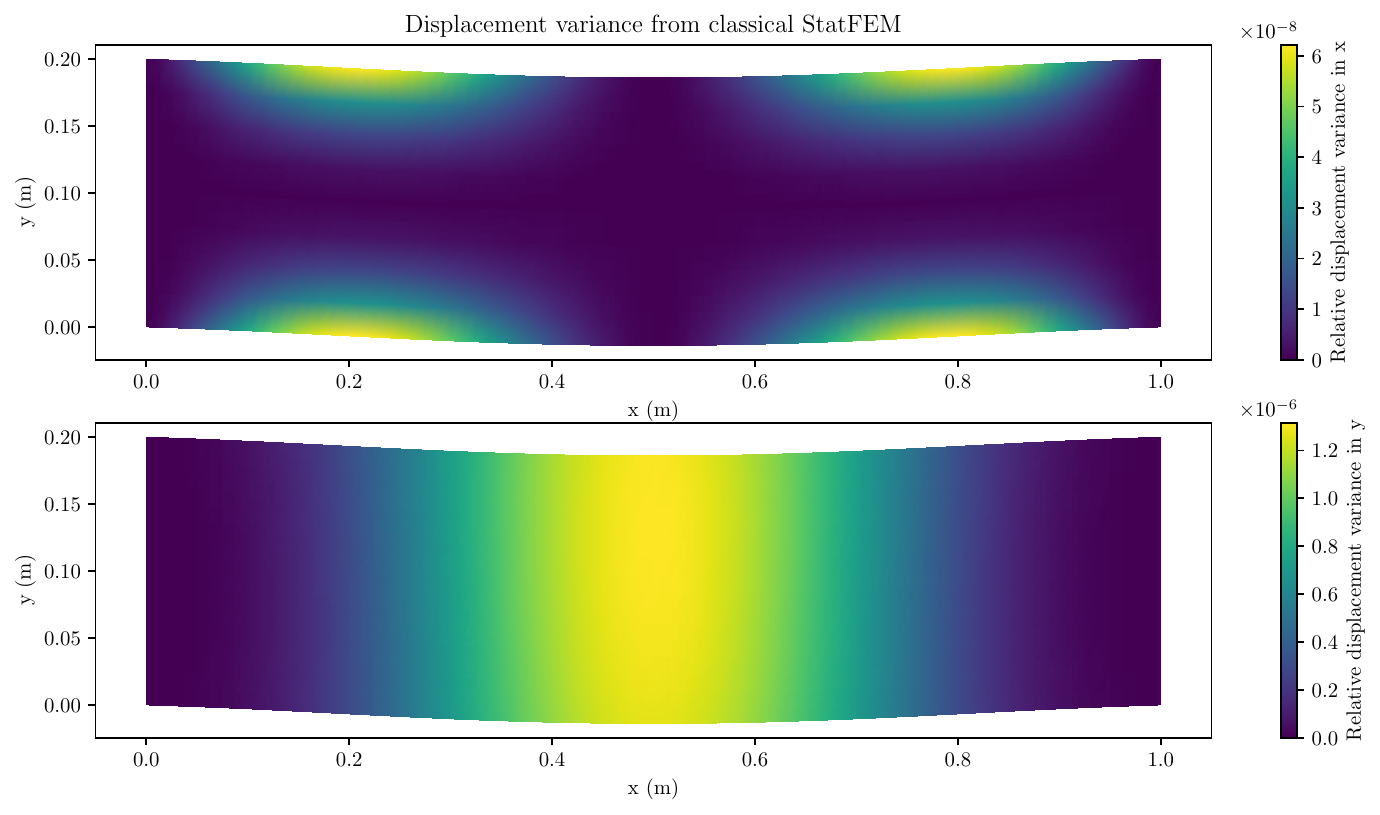}
		\caption{Classical statFEM}
		\label{fig: Cu-full displ variance stochastic force}
	\end{subfigure}
	\hfill
	\begin{subfigure}{0.49\textwidth}
		\centering
		\includegraphics[width=\textwidth]{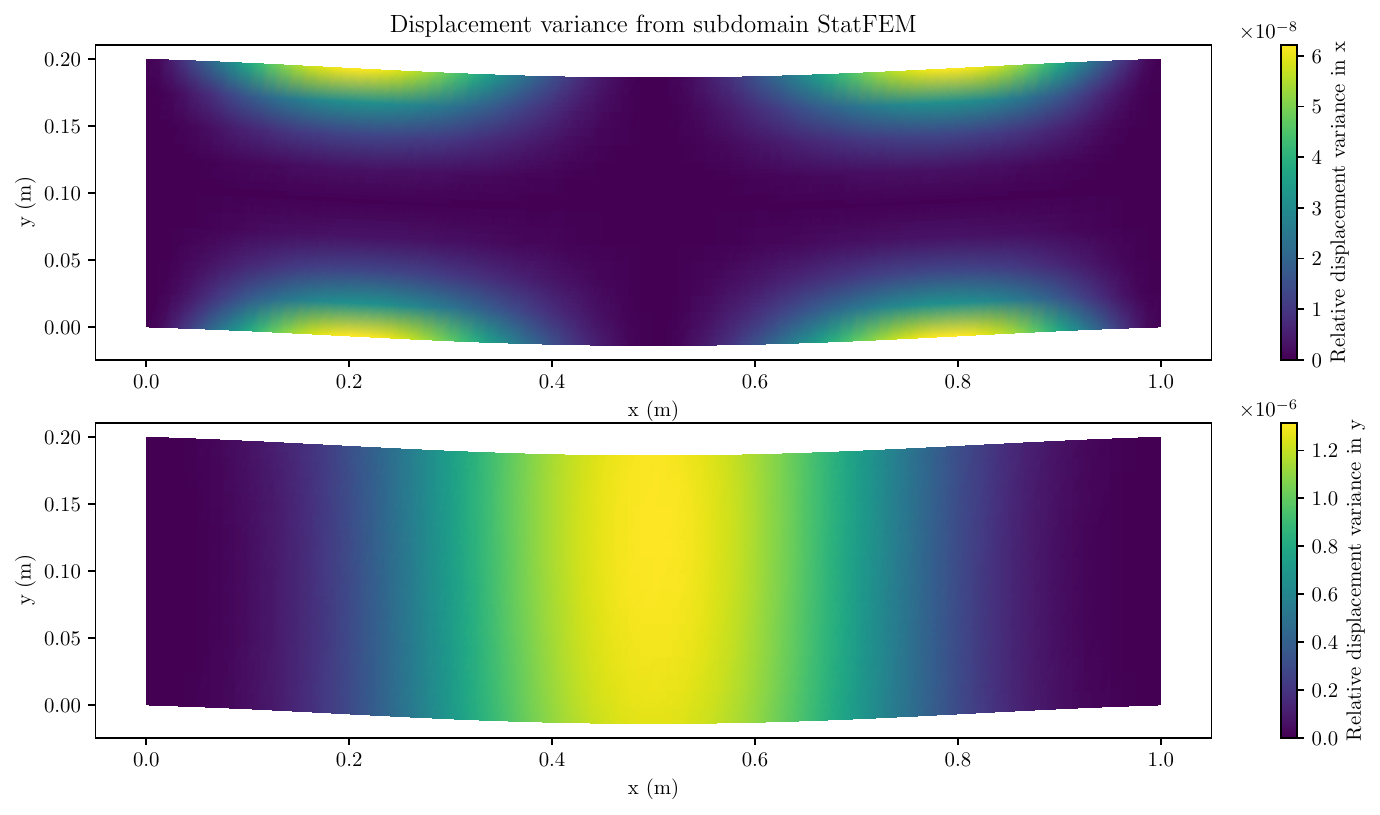}
		\caption{Subdomain statFEM}
		\label{fig: Cu-jax displ variance stochastic force}
	\end{subfigure}
	\caption{Computed displacement variance estimates obtained using classical statFEM and the proposed subdomain approach for the case where both the stiffness and the applied force are modelled as uncertain. (top) Relative displacement variance in x-direction. (bottom) Relative displacement variance in y-direction.}
\end{figure}

In this next study, the downward force applied to the beam was also modelled as a GP with a constant mean value of $5 \times 10^7$ N (shared across all top-surface nodes) and covariance modelled by a squared exponential kernel with length scale of $\ell_f = 10$, and a variance $\sigma^2_f = 1 \times 10^{10}$ N$^2$. The Young's modulus field was modelled using the same GP as in the previous study. The resulting covariance estimates obtained using classical statFEM and the proposed subdomain approach are shown in Figures \ref{fig: Cu-full displ variance stochastic force} and \ref{fig: Cu-jax displ variance stochastic force}, respectively. The relative $L_2$ norm error was found to be $8.87 \times 10^{-14}$, once again indicating exact agreement between the two approaches down to machine precision. These results demonstrate that the proposed subdomain approach produces estimates that are equivalent to the global uncertainty estimates obtained using classical statFEM.



\subsection{Computational Improvement Study}

\begin{figure}[h!]
	\centering
	\includegraphics[width=0.6\textwidth]{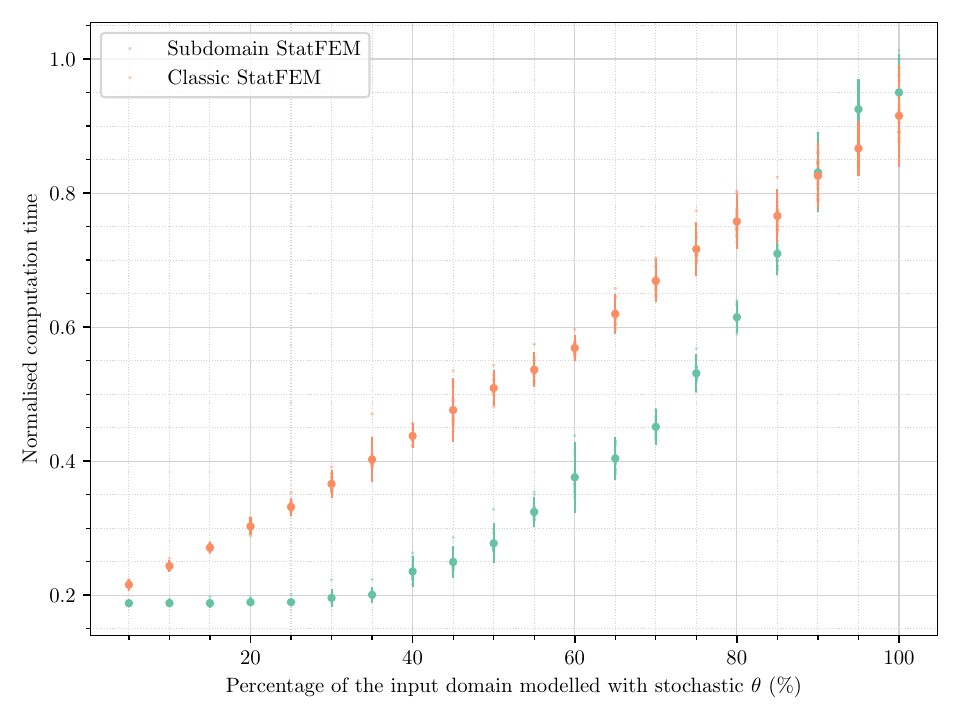}
	\caption{The normalised compute time versus the percentage of the domain modelled as stochastic when performing statFEM using the classical approach and the new subdomain approach, for the case where both the stiffness and the applied force are modelled as uncertain.}
	\label{fig: Compute Time vs Stochastic}
\end{figure}

\begin{figure}[h!]
	\centering
	\includegraphics[width=0.6\textwidth]{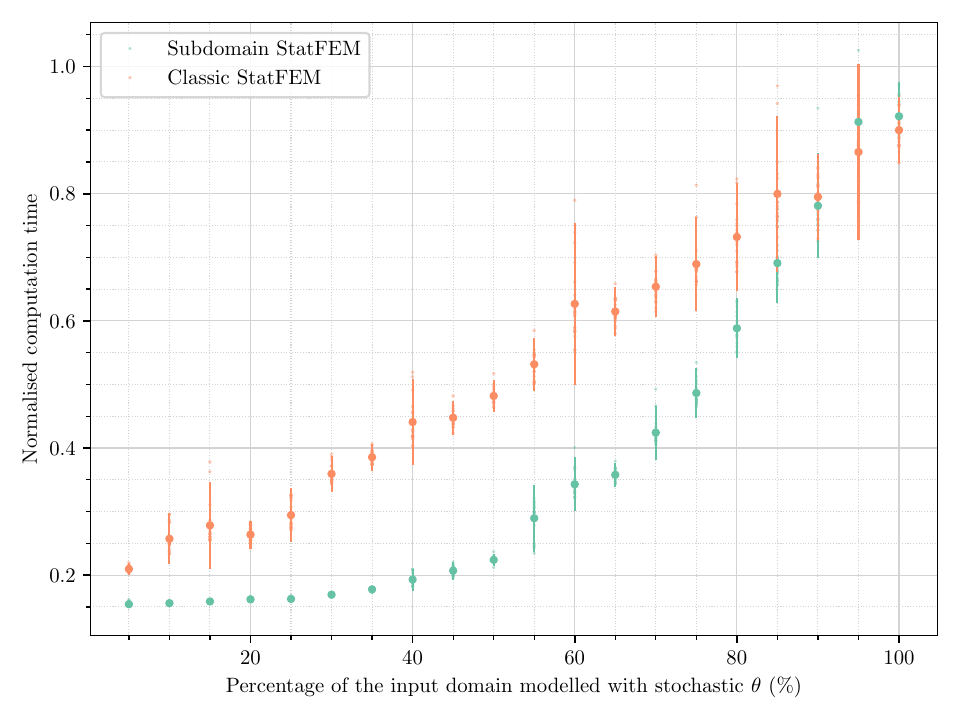}
	\caption{The normalised compute time versus the percentage of the domain modelled as stochastic when performing statFEM using the classical approach and the new subdomain approach, for the case where only the stiffness is modelled as uncertain.}
	\label{fig: Compute Time vs Stochastic param only}
\end{figure}

To evaluate the hypothetical computational improvement associated with the proposed approach, both implementations of statFEM were applied to a set of models with an increasing proportion of domain modelled with a random Young's Modulus. Each model was constructed using the same shared geometry and base mesh, whilst the proportion of the model modelled as having a random Young's Modulus was increased from 5\% to 100\% in intervals of 5\%. The computational time for each model was recorded across 20 repeats and normalised by the computational time for the model with a fully stochastic domain. The mean and variance of the normalised computational times were then calculated and are shown in Figures \ref{fig: Compute Time vs Stochastic} and \ref{fig: Compute Time vs Stochastic param only} for the case where both the stiffness and the applied force are modelled as uncertain, and the case where only the stiffness is modelled as uncertain, respectively.

The results of this study clearly demonstrate that the proposed subdomain approach can provide substantial computational improvements over the classical approach to statFEM. For example at 50\% of the domain with stochastic parameters there is an approximate 47\% reduction (on average) in computational time. As expected, this computational improvement decreases as the percentage of the domain modelled as stochastic increases, with no discernible improvement seen at the point where the entire domain is modelled as stochastic. In fact, minor additional computational overhead causes the proposed approach to be slightly slower than the classical approach when the entire domain is modelled as stochastic, however this difference is negligible. 

It is important to note that some model-driven computational savings can and were made using the original formulation of statFEM, by only considering elements where the kernel $C_{\theta} \neq 0$, i.e. only in elements where the model parameter is considered stochastic. However, the full-size stiffness matrix is still required when computing terms in Eq. \eqref{eq: Cu}, resulting in the presence of large matrix multiplications and inversions. The proposed subdomain approach avoids this associated overhead. 

\section{Conclusions and Future Work}

In this work, a new subdomain approach was proposed for modelling uncertainty in stochastic finite element problems, specifically the statistical finite element method (StatFEM), where prior engineering insight is employed to focus on the regions of interest. The proposed approach exploits the natural block structure of the FE system of equations when the solution domain is partitioned into two non-overlapping subdomains, characterised by the stochasticity of the elements, given an uncertain model parameter(s). The method allows for only the uncertain components of the model to be considered as random variables in the statFEM uncertainty quantification step, with deterministic quantities acting as affine transformations to the former. This separation of stochastic and deterministic components is highly advantageous, as it reduces the substantial computational overhead needed to compute the classical statFEM result for the same problem. The proposed methodology was applied to a classic 2D beam problem, with results demonstrating that the subdomain method produces estimates that are of mathematical equivalence, shown to be exact down to machine precision. 

This work provides a promising new approach to statFEM but will be applicable in all applications of statFEM where only a part of the domain contains random parameters, a common problem in engineering applications such as structural health monitoring and digital twinning, and opens up new avenues for further research in this field. 

\section{Acknowledgements}

The authors gratefully acknowledge the support of the UK Engineering and Physical Sciences Research Council (EPSRC) through the ROSEHIPS project (Grant EP/W005816/1). For the purpose of open access, the authors have applied a Creative Commons Attribution (CC BY) license to any Author Accepted Manuscript version arising. 
\newpage
\appendix

\section{Model Parameters}
\label{A: Model Parameters}

\begin{table}[h]
	\caption{Geometric and Material Properties}
	\begin{tabular}{lcc}\toprule
		Parameter & Value & Units \\\midrule
		Length (l) & 0.5 & m\\
		Height (h) & 0.02 & m\\
		Thickness (t) & 0.02 & m\\
		Cross-Sectional Area (A) & $t h$ & $\mathrm{m}^2$\\
		Second Moment of Area (I) & $t h^3 / 12$ & $\mathrm{m}^4$\\ 
		Young's Modulus (E) & $70$ & $\mathrm{GPa}$\\
		Shear Modulus (G) & $26$ & $\mathrm{GPa}$\\
		Poisson's Ratio ($\nu$) & 0.33 & -\\
		Shear Correction Factor ($\kappa$) & 5/6 & -\\
		\bottomrule
	\end{tabular}
	\label{table: geomat params}
\end{table}

\section{Schur Complement}
\label{A: Schur Complement}

The Schur complement arises naturally when solving systems of linear equations of the block form

\begin{equation}
	\begin{bmatrix}A & B \\ C& D \\ \end{bmatrix}\begin{bmatrix} x\\ y \end{bmatrix} = \begin{bmatrix} u \\ v \end{bmatrix}\ .	
	\label{Aeq: generic block matrix}
\end{equation}

Assuming the sub (block) matrix $A$ is invertible, $x$ can be eliminated from the system of equations using

\begin{equation}
	x = A^{-1}(u - By) \ .
	\label{Aeq: schur x term}
\end{equation}

Substituting into Eq.\eqref{Aeq: generic block matrix} one obtains

\begin{equation}
	(D - CA^{-1}B)y = v - CA^{-1}u \ .
\end{equation}

This form is often referred to as the \emph{reduced} equation. The matrix on the left-hand side of the above equation is known as the \emph{Schur complement} of the first block $A$, defining the complement as

\begin{equation}
	S \stackrel{\mathrm{def}}{=} D - CA^{-1}B \ .	
\end{equation}

Solving the reduced equation,

\begin{equation}
	y = (S)^{-1}(v - CA^{-1}u) \ .	
\end{equation}

Substituting back into Eq.\eqref{Aeq: schur x term}, one obtains

\begin{equation}
	x = (A^{-1} + A^{-1}BS^{-1}CA^{-1})u - A^{-1}BS^{-1}v \ .	
\end{equation}

Thus, the solution to the system of equations can be expressed in full as:

\begin{equation}
	\begin{bmatrix} x\\ y \end{bmatrix} = \begin{bmatrix} (A^{-1} + A^{-1}CS^{-1}CA^{-1}) & - A^{-1}BS^{-1} \\ -S^{-1}CA^{-1} & S^{-1} \\ \end{bmatrix}\begin{bmatrix} u \\ v \end{bmatrix} \ .
	\label{Aeq: schur full solution}
\end{equation}

Note that in practice, the matrix $A$ must be well-conditioned for Eq.\eqref{Aeq: schur full solution} to be numerically accurate.

Alternatively, if the Schur complement is defined as:

\begin{equation}
	S \stackrel{\mathrm{def}}{=} A - BD^{-1}C \ ,
\end{equation}

then the solution to the system of equations can instead be expressed as: 

\begin{equation}
	\begin{bmatrix} x\\ y \end{bmatrix} = \begin{bmatrix} S^{-1} & - S^{-1}BD^{-1} \\ -D^{-1}BS^{-1} & (D^{-1} + D^{-1}CS^{-1}BD^{-1}) \\ \end{bmatrix}\begin{bmatrix} u \\ v \end{bmatrix} \ .
	\label{Aeq: schur full solution B}
\end{equation}

\section{Affine Transformations of Gaussian Random Variables} \label{A: Affine Transforms}

The affine transformation $y = Ax + b$ of a multivariate normal, Gaussian random variable $x \sim \mathcal{N}(\mu, \Sigma)$ results in a new Gaussian random variable of the form
\begin{equation}
	y \sim \mathcal{N}(A\mu + b, A\Sigma A^T) \ .
\end{equation}

The cross-covariance between the variable $x$ and the transformed variable $y$ can be found using the standard properties of a covariance, such that:
\begin{equation}
	\mathrm{Cov}(x, Ax + b) = \mathrm{Cov}(x, Ax) = \Sigma A^T	
\end{equation}

\section{Sum of two Correlated Gaussian Random Variables} \label{A: Sum Gaussian Rvs}

For two correlated Gaussian random variables $xa$ and $z$, their distribution can be described as:  
\begin{equation}
	\begin{bmatrix} x \\ z \end{bmatrix} = \gaussianDistr{\begin{bmatrix} \bar{x} \\ \bar{z}\end{bmatrix}}{\begin{bmatrix} C_{xx} & C_{xz}\\ C_{zx} & C_{zz}\end{bmatrix}} \ .
	\label{eq: Gaussian joint}
\end{equation}

The sum of these variables, also under some affine transformation, $Aa + Bb + c$, is thus given by: 
\begin{equation}
	y \sim \mathcal{N}(A\bar{x} + B\bar{z} + c, \quad AC_{xx}A^T + AC_{xz}B^T + BC_{zx}A^T + BC_{zz}B^T)
\end{equation}

\section{Cross-Covariance of Gaussian Random Variables} \label{A: CrossCovar Gaussian Rvs}

Given $y = Ax + Bz$, for two jointly distributed random variables $x$ and $z$, the cross-covariance between $x$ and $y$ is:
\begin{equation}
	\text{Cov}(x, y) = \text{Cov}(x, Ax + Bz)
\end{equation}

Using the property $\text{Cov}(X, M + N) = \text{Cov}(X, M) + \text{Cov}(X, N)$:

\begin{equation}
	\text{Cov}(x, y) = \text{Cov}(x, Ax) + \text{Cov}(x, Bz)
\end{equation}

Now, applying the property $\text{Cov}(X, MZ) = \text{Cov}(X, Z)M^T$:

\begin{equation}
	\text{Cov}(x, y) = \text{Cov}(x, x)A^T + \text{Cov}(x, z)B^T
\end{equation}

The cross-covariance between $x$ and $x$ is therefore:
\begin{equation}
	C_{xy} = C_{xx}A^T + C_{xz}B^T	
\end{equation}

\section{Derivation of $C_{u_d}$} \label{A: Derivation C_{u_d}}

Given the normally distributed random variable $u_d$, one can compute its covariance as,
\begin{equation}
	C_{u_d} = \mathbb{E}[(u_d - \bar{u}_d)(u_d - \bar{u}_d)^T] = \mathbb{E}[u_d u_d^T] - \bar{u}_d \bar{u}_d^T \ .
\end{equation}

Substituting for $u_d = K_{dd}^{-1}(f_2 - K_{ds}u_s)$ one obtains,
\begin{equation}
	C_{u_d} = \mathbb{E}[K_{dd}^{-1}(f_2 - K_{ds}u_s)(K_{dd}^{-1}(f_2 - K_{ds}u_s))^T] - \bar{u}_d \bar{u}_d^T \ .
\end{equation}

Expanding the above and applying the property of expectations $\mathbb{E}[MZ] = M\mathbb{E}[Z]$ gives,
\begin{equation}
	C_{u_d} = K_{dd}^{-1}(\mathbb{E}[f_2 f_2^T] - \mathbb{E}[f_2 u_s^T]K_{ds}^T - K_{ds}\mathbb{E}[u_s f_2^T] + K_{ds}\mathbb{E}[u_s u_s^T]K_{ds}^T) - \bar{u}_d \bar{u}_d^T \ .
\end{equation}

Now, applying the total law of variance $\mathbb{E}[XX^T] = \text{Cov}(X) + \bar{X}\bar{X}^T$ one obtains,
\begin{equation}	
	C_{u_d} = K_{dd}^{-1}((C_{{f_2,f_2}} + \bar{f}_2 \bar{f}_2^T) - (C_{{f_2,u_s}} + \bar{f}_2 \bar{u}_s^T)K_{ds}^T - K_{ds}(C_{{u_s,f_2}} + \bar{u}_s \bar{f}_2^T) + K_{ds}(C_{u_s} + \bar{u}_s \bar{u}_s^T)K_{ds}^T) K_{dd}^{-T} - \bar{u}_d \bar{u}_d^T \ .
\end{equation}

Expanding the above and given $\bar{u}_d = K_{dd}^{-1}(\bar{f} - K_{ds}\bar{u}_s)$, it can be shown that terms involving the mean values will cancel, leaving only the covariance terms, resulting in the final expression for $C_{u_d}$ as:
\begin{equation}
	C_{u_d} = K_{dd}^{-1} C_{{f_2}{f_2}}K_{dd}^{-T} - K_{dd}^{-1}K_{ds}C_{u_s}K_{ds}^T K_{dd}^{-T} - K_{dd}^{-1}C_{{f_2}{u_s}}K_{sd}K_{dd}^{-T} + K_{dd}^{-1}K_{ds}C_{{u_s}{f_2}}K_{dd}^{-T}\ .
\end{equation}

\section{Derivation of $C_{{u_s}{u_d}}$} \label{A: Derivation C_{{u_s}{u_d}}}

Given the normally distributed random variables $u_s$ and $u_d$, one can compute their covariance as,
\begin{equation}
	C_{{u_s}{u_d}} = \mathbb{E}[(u_s - \bar{u}_s)(u_d - \bar{u}_d)^T] = \mathbb{E}[u_s u_d^T] - \bar{u}_s \bar{u}_d^T \ .
\end{equation}

Substituting for $u_d = K_{dd}^{-1}(f_2 - K_{ds}u_s)$ one obtains,
\begin{equation}
	C_{{u_s}{u_d}} = \mathbb{E}[u_s (K_{dd}^{-1}(f_2 - K_{ds}u_s))^T] - \bar{u}_s \bar{u}_d^T \ .
\end{equation}

Expanding the above and applying the property of expectations $\mathbb{E}[MZ] = M\mathbb{E}[Z]$ gives,
\begin{equation}
	C_{{u_s}{u_d}} = \mathbb{E}[u_s f_2^T]K_{dd}^{-T} - \mathbb{E}[u_s u_s^T]K_{sd} K_{dd}^{-T} - \bar{u}_s \bar{u}_d^T \ .
\end{equation}

Applying the total law of variance, $\mathbb{E}[XX^T] = \text{Cov}(X) + \bar{X}\bar{X}^T$, the above becomes,
\begin{equation}
	C_{{u_s}{u_d}} = (C_{{u_s}{f_2}} + \bar{u}_s \bar{f}_2^T)K_{dd}^{-T} - (C_{u_s} + \bar{u}_s \bar{u}_s^T)K_{sd} K_{dd}^{-T} - \bar{u}_s \bar{u}_d^T \ .
\end{equation}

Expanding the above and noting that $\bar{u}_d = K_{dd}^{-1}(\bar{f}_2 - K_{ds}\bar{u}_s)$, the final expression for $C_{{u_s}{u_d}}$ simplifies to,
\begin{equation}
	C_{{u_s}{u_d}} = C_{{u_s}{f_2}}K_{dd}^{-T} - C_{u_s} K_{sd} K_{dd}^{-T} \ .
\end{equation}

\section{Derivation of $C_{{u_s}{f_2}}$} \label{A: Derivation C_{{u_s}{f_2}}}

Given the normally distributed random variables $u_s$ and $f_2$, one can compute their covariance as,
\begin{equation}
	C_{{u_s}{f_2}} = \mathbb{E}[(u_s - \bar{u}_s)(f_2 - \bar{f}_2)^T] = \mathbb{E}[u_s f_2^T] - \bar{u}_s \bar{f}_2^T \ .
\end{equation}

Substituting for $u_s = \tilde{K}^{-1}(f_1 - K_{sd}K_{dd}^{-1}f_2)$, one obtains,
\begin{equation}
	C_{{u_s}{f_2}} = \mathbb{E}[\tilde{K}^{-1}(f_1 - K_{sd}K_{dd}^{-1}f_2) f_2^T] - \bar{u}_s \bar{f}_2^T \ .
\end{equation}

Expanding the above, applying the property of expectations $\mathbb{E}[MZ] = M\mathbb{E}[Z]$, and noting that $\tilde{K}$ is independent of $f_1$ and $f_2$, one obtains,
\begin{equation}
	C_{{u_s}{f_2}} = \mathbb{E}[\tilde{K}]^{-1}(\mathbb{E}[f_1 f_2^T] - K_{sd}K_{dd}^{-1}\mathbb{E}[f_2 f_2^T]) - \bar{u}_s \bar{f}_2^T \ .
\end{equation}

Applying the total law of variance, $\mathbb{E}[XX^T] = \text{Cov}(X) + \bar{X}\bar{X}^T$, the above can be expressed as,
\begin{equation}
	C_{{u_s}{f_2}} = \bar{\tilde{K}}^{-1}(C_{{f_1}{f_2}} - K_{sd}K_{dd}^{-1}C_{{f_2}{f_2}}) - \bar{\tilde{K}}^{-1}K_{sd}K_{dd}^{-1}(C_{{f_2}{f_2}} + \bar{f}_2\bar{f}_2^T) - \bar{u}_s \bar{f}_2^T \ .
\end{equation}

Finally, expanding the above and noting that $\bar{u}_s = \bar{\tilde{K}}^{-1}(\bar{f}_1 - K_{sd}K_{dd}^{-1}\bar{f}_2)$, the final expression for $C_{u_d}$ simplifies to,
\begin{equation}
	C_{{u_s}{f_2}} = \bar{\tilde{K}}^{-1}(C_{{f_1}{f_2}} - K_{sd}K_{dd}^{-1}C_{{f_2}{f_2}})  \ .	
\end{equation}

\newpage
\bibliographystyle{unsrtnatdrg}
\bibliography{references.bib}

\end{document}